\documentclass[11pt]{amsart}

\usepackage[T1]{fontenc}
\usepackage{lmodern}
\usepackage{amsmath,amssymb,amsthm}
\usepackage{microtype}
\usepackage[hidelinks]{hyperref}

\numberwithin{equation}{section}
\theoremstyle{plain}
\newtheorem{theorem}{Theorem}[section]
\newtheorem{corollary}[theorem]{Corollary}
\newtheorem{lemma}[theorem]{Lemma}
\newtheorem{proposition}[theorem]{Proposition}
\theoremstyle{plain}
\newtheorem{definition}[theorem]{Definition}
\newtheorem{example}[theorem]{Example}

\theoremstyle{remark}
\newtheorem{remark}[theorem]{Remark}

\newcommand{\TT}{\mathbb{T}}
\newcommand{\TP}{\mathbb{TP}}
\newcommand{\PP}{\mathbb{P}}
\newcommand{\CC}{\mathbb{C}}
\newcommand{\RR}{\mathbb{R}}
\newcommand{\ZZ}{\mathbb{Z}}
\newcommand{\tl}{\oslash}
\newcommand{\Res}{\operatorname{Res}}
\newcommand{\diag}{\operatorname{diag}}
\newcommand{\spread}{\operatorname{spread}}

\title[Tropical Second Main Theorem for Hypersurfaces]{A Tropical Second Main Theorem for  Hypersurfaces without Nondegeneracy}

\author[B. Huang \and T. B. Cao]{Bo Huang \and Tingbin Cao}
	
	\address[Bo Huang and Tingbin Cao]{Department of Mathematics, Nanchang University, Nanchang city, Jiangxi 330031, P. R. China}
	\email{huangbo4322@foxmail.com, tbcao@ncu.edu.cn (the corresponding author)}
	
	\thanks{The first author is supported by the National Natural Science Foundation of China (\#12571082), the Jiangxi Natural Science Foundation (\#20232ACB201005) and the Shandong Natural Science Foundation (\#ZR2024MA024)}
	\date{}



\begin{document}

\begin{abstract}
We prove the tropical analogue of the second main theorem for hypersurfaces, that is, of the defect
relation conjectured by Shiffman and proved by Ru. More precisely, for a tropical holomorphic map
$f\colon\RR^k\to\TP^n$ intersecting tropical hypersurfaces in general position, we establish the
corresponding second main theorem without any nondegeneracy hypothesis on the map and without any
growth condition. We first prove a correspondence between tropical hypersurfaces in general position
and complex homogeneous polynomials, then use the multivariate resultant to establish an inequality
for the support functions, and finally use the tropical Jensen formula to obtain the second main
theorem.  As a direct corollary, the total defect of a nonconstant
tropical holomorphic map is bounded above by $n+1$. We give examples that this constant cannot be lowered.
\end{abstract}

\maketitle

\section{Introduction and statements}

In classical Nevanlinna theory, for holomorphic curves in complex projective space, H.~Cartan \cite{cartan}
established the second main theorem for hyperplanes. His result is as follows:

\begin{theorem}\cite{cartan}
\label{thm:cartan}
Let $f=[f_0:\dots:f_n]\colon\CC\to\PP^n(\CC)$ be a linearly nondegenerate holomorphic curve,
$(f_0,\dots,f_n)$ a reduced representation, and $H_1,\dots,H_q$ hyperplanes in general position with
$q\ge n+1$. Then
\begin{equation}
(q-n-1)T_f(r)\le \sum_{j=1}^{q}N_f(r,H_j)-N_W(r,0)+O\bigl(\log^+(rT_f(r))\bigr),
\end{equation}
where the inequality holds outside an exceptional set of finite Lebesgue measure.
\end{theorem}

The defect of the curve $f$ with respect to a hyperplane $H$ is defined by
\[
\delta_f(H)=\liminf_{r\to\infty}\frac{m_f(r,H)}{T_f(r)}
=1-\limsup_{r\to\infty}\frac{N_f(r,H)}{T_f(r)} .
\]
As a corollary of Cartan's theorem one obtains the defect relation
\[
\sum_{j=1}^{q}\delta_f(H_j)\le n+1 .
\]

Extending this result from hyperplanes to hypersurfaces is an important problem in classical value
distribution theory. Shiffman \cite{shiffman} raised the following question. If the holomorphic curve is
algebraically nondegenerate and the hypersurfaces are in general position, is the sum of the defects
still bounded above by $n+1$?

In 2004, Ru \cite{ru} used the filtration technique to reduce the hypersurface case to the hyperplane case 
in a higher-dimensional projective space, and then applied a general form of the
second main theorem for hyperplanes (\cite[Theorem~3.1]{ru}) to obtain the following result.

\begin{theorem}\cite{ru}
\label{thm:ru}
Let $f\colon\CC\to\PP^n(\CC)$ be an algebraically nondegenerate holomorphic curve, and let
$D_1,\dots,D_q$ be hypersurfaces in general position, where $D_j$ is defined by a homogeneous
polynomial $Q_j$ of degree $d_j$ and $q\ge n+1$. Then for every $\varepsilon>0$,
\begin{equation}
\sum_{j=1}^{q}\frac{m_f(r,D_j)}{d_j}\le (n+1+\varepsilon)T_f(r),
\end{equation}
where the inequality holds outside an exceptional set of finite Lebesgue measure.
\end{theorem}

The defect of the curve $f$ with respect to a hypersurface $D$ is defined by
\[
\delta_f(D)=\liminf_{r\to\infty}\frac{m_f(r,D)}{dT_f(r)}
=1-\limsup_{r\to\infty}\frac{N_f(r,D)}{dT_f(r)} ,
\]
where $d=\deg D$. For the hypersurfaces $D_1,\dots,D_q$ of Theorem~\ref{thm:ru} one has the defect relation
\begin{equation}
\sum_{j=1}^{q}\delta_f(D_j)\le n+1 .
\end{equation}

Tropical geometry \cite{mik, Maclagan-15, Mik2006, Mik2020} provides another framework for these questions. In 2025,  Cao and Zheng \cite{Cao-Zheng25} initiated the study of  the second main theorem for tropical hypersurfaces; following the nondegenerate parameter method of Korhonen--Tohge \cite{kt} for tropical hyperplanes, they obtained a result that does not require the hypersurfaces to be in general position. Recently, Wang and Cao \cite{wangcao} proved the Cartan's second
main theorem for tropical hyperplanes in general position. They used the equivalence between the
general position condition and the tropical nonsingularity of the coefficient matrix of any
$n+1$ of the hyperplanes, and they obtained two forms of the second main theorem by means of a
tropical Cramer theorem. There are examples to show their results are sharp.

\begin{theorem}\cite[Theorem~1.7]{wangcao}
\label{thm:wangcao1}
Let $f=[f_0:\dots:f_n]\colon\RR\to\TP^n$ be a tropically linearly nondegenerate tropical holomorphic
curve, and let $V(P_1),\dots, V(P_q)$ be tropical hyperplanes in general position defined by tropical linear
polynomials $P_1,\dots,P_q$. If
\begin{equation}
\limsup_{r\to\infty}\frac{\log T_f(r)}{r}=0 ,
\end{equation}
then,
\begin{equation}
(q-n-1)T_f(r)\le \sum_{j=1}^{q}N(r,1_\TT\tl(P_j\circ f))-N(r,1_\TT\tl C(f))+o(T_f(r)) ,
\end{equation}
where $r$ tends to infinity outside an exceptional set of zero upper density, $C(f)$ is the Casorati determinant of $f$.
\end{theorem}

Compared with Theorem~\ref{thm:wangcao1}, the following second version removes the subnormal growth condition and the exceptional set,
replaces the counting term of the Casorati determinant by $R_f(r):=\sum_{i=0}^{n}N(r,1_\TT\tl f_i)$, and controls the error term
by $O(1)$. It yields
the defect relation for tropical hyperplanes in general position
\begin{equation}
\sum_{j=1}^{q}\delta_f(H_j)\le n+1 .
\end{equation}

\begin{theorem}\cite[Theorem~1.9]{wangcao}
\label{thm:wangcao2}Assume that $f$ is tropically linearly nondegenerate and that $V(P_1),\dots,V(P_q)$ are tropical hyperplanes in general position defined by tropical linear
polynomials $P_1,\dots, P_q.$ Then
\begin{equation}
(q-n-1)T_f(r)\le \sum_{j=1}^{q}N(r,1_\TT\tl(P_j\circ f))-\sum_{i=0}^{n}N(r,1_\TT\tl f_i)+O(1),
\end{equation}
where $O(1)$ is independent of $r$ and the inequality holds for all $r\ge0$. 
\end{theorem}

Thus, there is a natural question: how to obtain the tropical version of Ru's second main theorem
for hypersurfaces, namely Theorem~\ref{thm:ru}?

The main purpose of this paper is to answer this question. We prove a tropical version of Ru's
second main theorem for hypersurfaces, in the setting of tropical holomorphic maps
$f\colon\RR^k\to\TP^n$ intersecting tropical hypersurfaces in general position.

In fact, we will consider tropical holomorphic maps $f\colon\RR^k\to\TP^n$ in several variables, in the
framework of the tropical Nevanlinna theory of Cao and Peng \cite{caopeng}. We
associate a family of tropical hypersurfaces in general position with a family of complex homogeneous polynomials such that any $n+1$ of them have no common zero, and we combine this correspondence with properties of the
multivariate resultant to obtain an inequality for the support functions. It is available at every value $f(r\theta)$ of the
map with $r\ge0$ and $\theta$ in the unit sphere $S^{k-1}(1)\subset\RR^k$. We average the resulting
estimate of the Weil functions over the sphere, and we then use the tropical Jensen formula. This yields the following second main theorem, which is regarded as the tropical analogue of the Ru's second main theorem (Theorem \ref{thm:ru}).

\begin{theorem}[Second main theorem]
\label{thm:main}
Let
$f=[f_0:\dots:f_n]\colon\RR^k\to\TP^n$ be a nonconstant tropical holomorphic map with reduced representation
$(f_0,\dots,f_n)$, and let $Q_1,\dots,Q_q$ be homogeneous tropical polynomials of degrees
$d_1,\dots,d_q$ defining, in the sense of Definition~\ref{def:trophypersurface}, tropical
hypersurfaces $V(Q_1),\dots,V(Q_q)$ in general position,
where $k\ge1$ and $q\ge n+1.$ Then, for all $r\ge 0$,
\begin{equation}
\label{eq:smt}
(q-n-1)T_f(r)\le \sum_{j=1}^{q}\frac{N_f(r,V(Q_j))}{d_j}-\sum_{i=0}^{n}N(r,1_\TT\tl f_i)+O(1),
\end{equation}
where the term $O(1)$ is independent of $r$.
\end{theorem}
As a direct corollary, we have defect relation as follows.
\begin{corollary}
\label{cor:defect}
For a nonconstant tropical holomorphic map $f$ satisfying the hypotheses of Theorem~\ref{thm:main}, then
\begin{equation}
\sum_{j=1}^{q}\delta_f(V(Q_j))\le n+1 .
\end{equation}
\end{corollary}

Keeping in \eqref{eq:smt} the term in the coordinates, instead of discarding it as one does when
passing to the defect relation, gives the following sharper statement.

\begin{corollary}[A sharpened form]
\label{cor:sharpened}
For a nonconstant tropical holomorphic map $f$ satisfying the hypotheses of Theorem~\ref{thm:main},
\begin{equation}
\label{eq:sharpened}
\sum_{j=1}^{q}\delta_f(V(Q_j))+\sum_{i=0}^{n}\liminf_{r\to\infty}\frac{N(r,1_\TT\tl f_i)}{T_f(r)}
\le n+1 .
\end{equation}
In particular, if
\[
c_f:=\liminf_{r\to\infty}\frac{1}{T_f(r)}\sum_{i=0}^{n}N(r,1_\TT\tl f_i),
\]
then $\sum_{j=1}^{q}\delta_f(V(Q_j))\le n+1-c_f$; hence equality in \eqref{eq:sharpened} forces
$c_f=0$.
\end{corollary}

\begin{proof}
Divide \eqref{eq:smt} by $T_f(r)$ and pass to the limit inferior, using $T_f(r)\to\infty$:
\[
\liminf_{r\to\infty}\sum_{j=1}^{q}\frac{N_f(r,V(Q_j))}{d_jT_f(r)}\ \ge\ (q-n-1)+c_f .
\]
Since $\delta_f(V(Q_j))=1-\limsup_r N_f(r,V(Q_j))/(d_jT_f(r))$ and the limsup of a sum does not
exceed the sum of the limsups,
\[
\sum_{j=1}^{q}\delta_f(V(Q_j))\ \le\ q-(q-n-1)-c_f\ =\ n+1-c_f ,
\]
which is stronger than \eqref{eq:sharpened} because
$\sum_{i=0}^{n}\liminf\le\liminf\sum_{i=0}^{n}$. \qedhere
\end{proof}

The second sum in \eqref{eq:sharpened} is the quantity $R_f(r)=\sum_{i=0}^{n}N(r,1_\TT\tl f_i)$ that
replaces the Casorati determinant in Theorem~\ref{thm:main}, and keeping it yields the quantitative
statement that a map whose coordinates have many zeros has a correspondingly smaller total defect.
This is the tropical counterpart of the fact that a degenerate complex curve, whose image lies in a
linear subspace of dimension $k<n$, satisfies the better bound $\sum_j\delta_f(D_j)\le k+1$.

Theorem~\ref{thm:main} is the tropical version of Ru's second main theorem for hypersurfaces.
It extends the estimate in Theorem~\ref{thm:wangcao2} from tropical hyperplanes to tropical
hypersurfaces and from tropical holomorphic curves to tropical holomorphic maps in several
variables. The estimate holds for all $r\ge 0$ and assumes
neither a growth condition on the map nor tropical algebraic nondegeneracy. It may also be noted that when \(k=1\), Theorem~\ref{thm:main} reduces to the tropical version of
Ru's second main theorem for tropical holomorphic curves.
In fact, our initial idea was to adapt Ru's proof strategy to the tropical semiring and to
derive a tropical version using Hilbert's Nullstellensatz and filtration techniques.
However, the classical Hilbert Nullstellensatz does not admit a direct ring-theoretic
analogue in the tropical semiring, so Ru's filtration argument cannot be carried over
verbatim. We therefore changed our approach: the proof of \eqref{eq:main} is reduced to
the following support function inequality. We then observed that a family of tropical
hypersurfaces in general position corresponds to a family of complex homogeneous
polynomials any $n+1$ of which have no common zero, which is equivalent to the
nonvanishing of the resultant of any $n+1$ of these polynomials. Using properties of the
resultant, we then prove the support function inequality. Our proof does not rely on the
tropical logarithmic derivative lemma, and it does not involve Casorati determinants or
the tropical Cramer theorem. This is precisely why both the growth condition and the
exceptional set can be removed simultaneously.

Finally, in Section~\ref{sec:drefinement} we examine the constant $n+1$ itself. We first give an example to show that it
is sharp: for $n=3$ and $d=2$ there are six tropical hypersurfaces in general position for which
$\sum_j\delta_f(V(Q_j))=n+1$ exactly (Example~\ref{prop:sharp}), so that Corollary~\ref{cor:defect}
cannot be improved by lowering the constant. We then address the natural question whether the
constant can be refined to $(n+1)/d$, as in the complex theory, and show that it cannot.

\section{Preliminaries}

In this section we first introduce the tropical semiring, the tropical projective space, and tropical
hypersurfaces in general position. We then recall the basic functions and formulas of tropical
Nevanlinna theory. Finally, we state the properties of the multivariate resultant that are needed in
the proof of the main theorem. Throughout, $n\ge1$ denotes the dimension of the tropical projective
space $\TP^n$ and $k\ge1$ the dimension of the domain $\RR^k$.

\subsection{Notions from the tropical semiring}

We first introduce the tropical semiring \cite{hs,lt}. Let $\TT:=\RR\cup\{-\infty\}$. Tropical addition and
tropical multiplication are defined on $\TT$ by
\[
x\oplus y:=\max\{x,y\},\qquad x\otimes y:=x+y .
\]
We also use the notation
\[
x\tl y=\frac{x}{y}\tl:=x-y,\qquad x^{\otimes\alpha}:=\alpha x\quad(\alpha\in\RR).
\]
The identity elements of the tropical operations are $0_{\TT}=-\infty$ for addition and
$1_{\TT}=0$ for multiplication. Thus $(\TT,\oplus,\otimes)$ is a commutative semiring, called the
tropical semiring and also known as the max-plus semiring.

The tropical projective space is defined as in \cite[\S4]{kt}. Let $n\ge 0$. On
$\TT^{n+1}\setminus\{(0_{\TT},\dots,0_{\TT})\}$ define the equivalence relation $\sim$ by
\[
(a_0,\dots,a_n)\sim(b_0,\dots,b_n)
\]
if and only if there exists $\lambda\in\RR$ such that
\[
(a_0,\dots,a_n)=\lambda\otimes(b_0,\dots,b_n)=(\lambda+b_0,\dots,\lambda+b_n).
\]
The quotient space
\[
\TP^n:=\TT^{n+1}\setminus\{(0_{\TT},\dots,0_{\TT})\}\big/\sim
\]
is called the $n$-dimensional tropical projective space. The equivalence class of $(a_0,\dots,a_n)$
is denoted by $[a_0:\dots:a_n]$ and is called the homogeneous coordinates of the point.
Equivalently, adding the same real number to all coordinates yields the same point of $\TP^n$.

\begin{definition}[Tropical homogeneous polynomial]
\label{def:tropoly}
Fix integers $n\ge 1$ and $q\ge n+1$, and use the max-plus operations. For $j=1,\dots,q$, a nonzero
homogeneous tropical polynomial is written as
\begin{equation}
\label{eq:tropoly}
Q_j(v)=\bigoplus_{I\in S_j}a_{jI}\otimes v^{I}=\max_{I\in S_j}\{a_{jI}+I\cdot v\},
\qquad |I|=d_j\ge 1,
\end{equation}
where $v\in\TP^n$, $v^{I}:=v_0^{\otimes I_0}\otimes\cdots\otimes v_n^{\otimes I_n}=I\cdot v$,
$I=(I_0,\dots,I_n)\in\mathbb{N}^{n+1}$ is a multi-index of nonnegative integers, and
$|I|=\sum_{i}I_i$. The set $S_j$ is nonempty and finite and records only those monomials whose
coefficients are finite real numbers; $d_j$ is the common total degree of these monomials. Write
\[
a_j^+:=\max_{I\in S_j}a_{jI},\qquad a_j^-:=\min_{I\in S_j}a_{jI}.
\]
\end{definition}

We next define the support function $h_j$ and the normalized support function $p_j$ of the nonzero
homogeneous tropical polynomial $Q_j$, together with the maximum coordinate function $U$, and we
record two estimates that are used repeatedly below.

\begin{lemma}
\label{lem:support}
Let $Q_j$ be as in \eqref{eq:tropoly}, and set
\begin{equation}
\label{eq:hpU}
h_j(v):=\max_{I\in S_j}I\cdot v,\qquad p_j(v):=\frac{h_j(v)}{d_j},\qquad
U(v):=\max_{0\le i\le n}v_i .
\end{equation}
Then for every $v\in\TT^{n+1}$,
\begin{equation}
\label{eq:sandwich}
h_j(v)+a_j^-\le Q_j(v)\le h_j(v)+a_j^+ ;
\end{equation}
and
\begin{equation}
\label{eq:pU}
p_j(v)\le U(v).
\end{equation}
\end{lemma}

\begin{proof}
(i) For each $I\in S_j$, the inequalities $a_j^-\le a_{jI}\le a_j^+$ give
$a_j^-+I\cdot v\le a_{jI}+I\cdot v\le a_j^++I\cdot v$. Taking the maximum over $I$ yields
\eqref{eq:sandwich}.

(ii) For each $I\in S_j$, from $I_i\ge 0$ and $\sum_{i=0}^{n}I_i=d_j$ we obtain
\[
I\cdot v=\sum_{i=0}^{n}I_iv_i\le\sum_{i=0}^{n}I_iU(v)=d_jU(v).
\]
Taking the maximum over these $I$ gives $h_j(v)\le d_jU(v)$, and dividing by $d_j>0$ yields
\eqref{eq:pU}.
\end{proof}

\begin{definition}[Tropical hypersurface]
\label{def:trophypersurface}
Let $Q_j$ be as in \eqref{eq:tropoly} and, for $v\in\TP^n$, put
\[
Q_j(v):=\max_{I\in S_j}(a_{jI}+I\cdot v)\in\RR\cup\{-\infty\}.
\]
The set
\begin{equation}
\label{eq:trophypersurface}
V(Q_j):=\Bigl\{v\in\TP^n\ \Big|\ \text{at least two monomials of }Q_j
\text{ attain the value }Q_j(v)\Bigr\}
\end{equation}
is called the tropical hypersurface defined by $Q_j$
(cf.\ \cite[Definition~3.1.1]{Maclagan-15} and \cite[\S1]{odagiri}). Here, if $v_i=-\infty$ for
some $i$, then every monomial $v^{I}$
with $I_i>0$ vanishes at $v$, that is, $a_{jI}+I\cdot v=-\infty$; in particular
$Q_j(v)=-\infty$ exactly when all monomials of $Q_j$ vanish at $v$, and in that case
\emph{every} monomial attains the value $Q_j(v)$.

Consequently, if $Q_j$ is a single monomial, then at every $v$ exactly one monomial attains
$Q_j(v)$, and hence $V(Q_j)=\emptyset$; in this case $Q_j$ is said to define \emph{no} tropical
hypersurface, and such polynomials are not considered in this paper. Thus every $Q_j$ occurring
below defines a nonempty tropical hypersurface. This is the counterpart of the classical fact
that a nonzero homogeneous form over $\CC$ always has zeros, so that a complex hypersurface is
never empty.
\end{definition}

\begin{remark}
\label{rem:boundary}
By Definition~\ref{def:trophypersurface}, the set $V(Q_j)$ also contains the boundary strata of
$\TP^n$ on which $Q_j$ vanishes identically. This is used in the proof of Lemma~\ref{lem:t0}:
the limit point $w$ constructed there may have coordinates equal to $-\infty$, and the argument
requires that such a point belong to $V(Q_j)$ whenever at least two monomials of $Q_j$ vanish
there. In the literature the corner locus is usually described inside the tropical torus
(see \cite[Definition~3.1.1]{Maclagan-15} and \cite[\S1]{odagiri}); the convention adopted in
Definition~\ref{def:trophypersurface} extends the same description to the compact space $\TP^n$,
as is also done in \cite{Cao-Zheng25}, where tropical hypersurfaces are considered with $\TP^n$
as ambient space.
\end{remark}

\begin{definition}[General position]
\label{def:generalposition}
The hypersurfaces $V(Q_1),\dots,V(Q_q)$ are said to be in general position in $\TP^n$ if
\begin{equation}
\label{eq:gp}
\bigcap_{j\in T}V(Q_j)=\emptyset
\end{equation}
for every subset $T\subset\{1,\dots,q\}$ with $|T|=n+1$. In other words, any $n+1$ of the
hypersurfaces $V(Q_j)$ have no common point.
\end{definition}

\subsection{Tropical Nevanlinna theory}

Tropical Nevanlinna theory was introduced by Halburd and Southall \cite{hs}, who defined the characteristic
function for tropical meromorphic functions of one variable and established the tropical
Poisson--Jensen formula and the first main theorem. Laine and Tohge \cite{lt} then extended the slopes to
arbitrary real numbers and proved the second main theorem under the condition that the hyperorder is
less than one. In 2016, Korhonen and Tohge \cite{kt} extended the theory to holomorphic curves in tropical
projective space. Cao and Peng \cite{caopeng} developed the theory for tropical holomorphic maps on $\RR^k$, and
we refer to that paper for the definitions and the main results of the theory. Below we recall the
several-variable notions, together with their one-variable case $k=1$.

Let $S^{k-1}:=S^{k-1}(1)=\{\theta\in\RR^k:|\theta|=1\}$, let $d\sigma$ be the surface measure on
$S^{k-1}$, and let $\omega_k:=\sigma(S^{k-1})$ be its total mass.

\begin{definition}[Tropical meromorphic function]
\label{def:tropmero}
A function $f\colon\RR^k\to\TT$ is called a tropical meromorphic function if,
\begin{equation}
\label{eq:tropmero}
f(x)=\Bigl(\bigoplus_{i=0}^{+\infty}a_i\otimes x^{\otimes\mathbf{m}_i}\Bigr)\tl
\Bigl(\bigoplus_{j=0}^{+\infty}b_j\otimes x^{\otimes\mathbf{n}_j}\Bigr),
\end{equation}
where $x=(x_1,\dots,x_k)\in\RR^k$, $\mathbf{m}_i,\mathbf{n}_j\in\RR^k$,
$x^{\otimes\mathbf{m}_i}:=m_{i1}x_1+\cdots+m_{ik}x_k$, and $a_i,b_j\in\TT$. In ordinary arithmetic
this means
\[
f(x)=\max_{i\ge0}\{a_i+\mathbf{m}_i\cdot x\}-\max_{j\ge0}\{b_j+\mathbf{n}_j\cdot x\},
\]
so that $f$ is a continuous piecewise linear function on $\RR^k$. For $k=1$ this is simply a
continuous piecewise linear function $f\colon\RR\to\TT$.
\end{definition}

\begin{definition}[Poles and roots]
\label{def:mult}
Let $f\colon\RR^k\to\TT$ be a tropical meromorphic function. For
$x\in\RR^k$ and $\varphi\in S^{k-1}$ set
\begin{align}
\partial^+_{\varphi}f(x)&:=\lim_{h\to0^+}\frac{f(x+h\varphi)-f(x)}{h},\label{eq:Jf}\\
J_f(x;\varphi)&:=\partial^+_{\varphi}f(x)+\partial^+_{-\varphi}f(x).\notag
\end{align}
A point $x$ is called smooth if $J_f(x;\varphi)=0$ for every $\varphi$. It is called a pole if
$J_f(x;\varphi_0)<0$ for some $\varphi_0$, and its multiplicity is
\[
\nu_f(x):=\frac{1}{\omega_k}\int_{\{J_f(x;\varphi_0)<0\}}|J_f(x;\varphi_0)|\,d\sigma(\varphi_0);
\]
otherwise $x$ is called a root, with multiplicity
\[
\nu_{1_\TT\tl f}(x):=\frac{1}{\omega_k}\int_{\{J_f(x;\varphi_0)>0\}}J_f(x;\varphi_0)\,d\sigma(\varphi_0).
\]
For $k=1$ we have $S^{0}(1)=\{-1,1\}$, $\omega_1=2$, and
$J_f(x;1)=J_f(x;-1)=f'_+(x)-f'_-(x)=:\omega_f(x)$; hence $x$ is a pole of multiplicity $-\omega_f(x)$
if $\omega_f(x)<0$, and a root of multiplicity $\omega_f(x)$ if $\omega_f(x)>0$.
\end{definition}

\begin{definition}[Tropical entire function]
\label{def:tropentire}
A tropical meromorphic function without poles is called a tropical entire function; equivalently, it is
a continuous convex piecewise linear function on $\RR^k$. For $k=1$ this is a continuous convex
piecewise linear function $f\colon\RR\to\TT$.
\end{definition}

Let $f$ be a tropical meromorphic function and write $f^+(x):=\max\{f(x),0\}$. The function
\begin{equation}
\label{eq:m}
m(r,f):=\frac{1}{\omega_k}\int_{S^{k-1}}f^+(r\theta)\,d\sigma(\theta)
\end{equation}
is called the tropical proximity function of $f$; see \cite[Definition 3.7]{caopeng}. For $k=1$ the sphere
$S^{0}(1)$ consists of the two points $-1$ and $1$ and $\omega_1=2$, so that
$m(r,f)=\frac{1}{2}\bigl(f^+(r)+f^+(-r)\bigr)$. The function
\begin{equation}
\label{eq:N}
N(r,f):=\frac{1}{2}\int_0^r n(t,f)\,dt
\end{equation}
is called the tropical counting function of $f$, where
\begin{equation}
\label{eq:n}
n(t,f):=\frac{1}{\omega_k}\int_{S^{k-1}}n(t,f_\theta)\,d\sigma(\theta),
\qquad
n(t,f_\theta):=\sum_{\substack{|s|<t\\ J_{f_\theta}(s;1)<0}}|J_{f_\theta}(s;1)|
\end{equation}
counts the poles of the slice $f_\theta(s):=f(s\theta)$ in the disc $|s|<t$; see
\cite[Definition 3.9]{caopeng}. For $k=1$ the two slices are $f_1=f$ and $f_{-1}(s)=f(-s)$, hence
$n(t,f)=\sum_{|s|<t,\,\omega_f(s)<0}|\omega_f(s)|$ and
$N(r,f)=\frac{1}{2}\sum_{|b_\nu|<r}|\omega_f(b_\nu)|(r-|b_\nu|)$. Finally, the function
\begin{equation}
\label{eq:T}
T(r,f):=m(r,f)+N(r,f)
\end{equation}
is called the tropical characteristic function of $f$; for $k=1$ the formula is the same.

Let $f_0,\dots,f_n$ be tropical entire functions on $\RR^k$ with no common tropical root, that is, no
point of $\RR^k$ at which all of them fail to be differentiable, and write
\[
f=[f_0:\dots:f_n]\colon\RR^k\to\TP^n,\qquad \mathbf{f}=(f_0,\dots,f_n)\colon\RR^k\to\TT^{n+1}.
\]
Following \cite[Definition 5.1]{caopeng}, we call $f$ a tropical holomorphic map and $\mathbf{f}$ a reduced
representation of $f$, and we write
\[
\|\mathbf{f}(x)\|:=\max_{0\le i\le n}f_i(x).
\]
For the above tropical holomorphic map $f$, the function
\begin{equation}
\label{eq:Tf}
T_f(r):=\frac{1}{\omega_k}\int_{S^{k-1}}\|\mathbf{f}(r\theta)\|\,d\sigma(\theta)-\|\mathbf{f}(0)\|,
\qquad r\ge0,
\end{equation}
is called the characteristic function of $f$; see \cite[Definition 5.2]{caopeng}. For $k=1$ the sphere $S^0(1)$
consists of the two points $-1$ and $1$, the normalized integral is the arithmetic mean of the values
at $r$ and at $-r$, and \eqref{eq:Tf} is the characteristic function of a tropical holomorphic curve.
The function $T_f$ does not depend on the choice of the reduced representation. It is convex in $r$
and $T_f(0)=0$, the convexity being proved as in \cite[Lemma 3.13]{caopeng}.

We next define the Weil function, the proximity function and the counting function with respect to
tropical hypersurfaces, following \cite[Definition 5.9]{caopeng}. Let $f\colon\RR^k\to\TP^n$ be a tropical
holomorphic map, let $Q_j$ be a homogeneous tropical polynomial of degree $d_j$ as in
Definition~\ref{def:tropoly}, and let $V(Q_j)$ be the tropical hypersurface defined by $Q_j$ as in
Definition~\ref{def:trophypersurface}.

Write $\|a_j\|:=\max_{I\in S_j}a_{jI}=a_j^+$. The function
\begin{equation}
\label{eq:mf}
m_f(r,V(Q_j)):=\frac{1}{\omega_k}\int_{S^{k-1}}\lambda_{V(Q_j)}(f(r\theta))\,d\sigma(\theta)
\end{equation}
is called the tropical proximity function of $f$ with respect to $V(Q_j)$, where
$\lambda_{V(Q_j)}(f(x))$ is the tropical Weil function defined by
\begin{align}
\lambda_{V(Q_j)}(f(x))
&:=\frac{\|\mathbf{f}(x)\|^{\otimes d_j}\otimes\|a_j\|}{Q_j(f)(x)}\tl\notag\\
&=d_j\|\mathbf{f}(x)\|+\|a_j\|-Q_j(f)(x)\notag\\
&=d_jU(\mathbf{f}(x))+a_j^+-Q_j(f)(x).\label{eq:weil}
\end{align}
Here $Q_j(f)(x):=Q_j(f_0(x),\dots,f_n(x))$. For $k=1$ the normalized integral in \eqref{eq:mf} is
the arithmetic mean
$\frac{1}{2}\bigl(\lambda_{V(Q_j)}(f(r))+\lambda_{V(Q_j)}(f(-r))\bigr)$. The function
\[
N_f(r,V(Q_j)):=N(r,1_\TT\tl Q_j(f))
\]
is called the tropical counting function of $f$ with respect to $V(Q_j)$.

Finally, we recall the tropical Jensen formula in several variables \cite[(11)]{caopeng}. For a tropical
meromorphic function $f$ on $\RR^k$,
\begin{equation}
\label{eq:jensen}
\frac{1}{\omega_k}\int_{S^{k-1}}f(r\theta)\,d\sigma(\theta)=N(r,-f)-N(r,f)+O(1)
\qquad(r\ge0),
\end{equation}
where $N(r,-f)$ is the counting function of the zeros of $f$. For a tropical entire function $u$ on
$\RR^k$ we have $N(r,u)=0$ and $N(r,-u)=N(r,1_\TT\tl u)$, and the exact form of \eqref{eq:jensen} gives
\begin{equation}
\label{eq:Nk}
N(r,1_\TT\tl u)=\frac{1}{\omega_k}\int_{S^{k-1}}u(r\theta)\,d\sigma(\theta)-u(0).
\end{equation}
For $k=1$ the normalized integral is the arithmetic mean, so \eqref{eq:Nk} reads
$N(r,1_\TT\tl u)=\frac{1}{2}\bigl(u(r)+u(-r)\bigr)-u(0)$; in particular $N(r,1_\TT\tl u)\ge0$.

\begin{proposition}[First main theorem]
\label{prop:fmt}
\cite[Theorem 5.10]{caopeng} Let $f\colon\RR^k\to\TP^n$ be a tropical holomorphic map, let $Q_j$ be a
homogeneous tropical polynomial of degree $d_j$ (Definition~\ref{def:tropoly}), and let $V(Q_j)$ be
its tropical hypersurface (Definition~\ref{def:trophypersurface}). Then, for every $r\ge 0$,
\begin{equation}
\label{eq:fmt}
m_f(r,V(Q_j))+N_f(r,V(Q_j))=d_jT_f(r)+O(1),
\end{equation}
where $O(1)$ is independent of $r$.
\end{proposition}

\subsection{Resultant theory}

\begin{definition}[Multivariate resultant]
\label{def:resultant}
\cite[Theorem (2.3)]{cox} Let $d_0,\dots,d_n\ge 1$. For $i=0,\dots,n$, let
$F_i\in\CC[x_0,\dots,x_n]$ be a homogeneous polynomial of degree $d_i$, written as
\[
F_i=\sum_{|I|=d_i}c_{i,I}x^{I},
\]
where $I=(I_0,\dots,I_n)\in\ZZ_{\ge0}^{n+1}$, $|I|=I_0+\dots+I_n$, and
$x^{I}=x_0^{I_0}\cdots x_n^{I_n}$. Regard all the coefficients $c=(c_{i,I})$ as indeterminates. The
unique polynomial $\Res\in\ZZ[c]$ with the following properties is called the resultant of
$F_0,\dots,F_n$, where $\Res(F_0,\dots,F_n)$ denotes the value obtained from $\Res$ by replacing
$c_{i,I}$ with the corresponding coefficient of $F_i$:
\begin{enumerate}
\item[(a)] for any $F_0,\dots,F_n\in\CC[x_0,\dots,x_n]$ homogeneous of degrees $d_0,\dots,d_n$
respectively, the system $F_0=\dots=F_n=0$ has a nonzero solution in $\CC^{n+1}$ if and only if
$\Res(F_0,\dots,F_n)=0$;
\item[(b)] $\Res(x_0^{d_0},\dots,x_n^{d_n})=1$;
\item[(c)] $\Res$ is irreducible in $\CC[c]$.
\end{enumerate}
\end{definition}

Throughout the sequel we write
\[
D:=d_0d_1\cdots d_n .
\]

\begin{lemma}
\label{lem:reshom}
\cite[Theorem (3.1)]{cox} Let $F_0,\dots,F_n\in\CC[x_0,\dots,x_n]$ be homogeneous polynomials of
degrees $d_0,\dots,d_n$ respectively. Then for every $j=0,\dots,n$ and $\lambda\in\CC$,
\begin{equation}
\label{eq:reshom}
\Res(F_0,\dots,\lambda F_j,\dots,F_n)=\lambda^{D/d_j}\Res(F_0,\dots,F_n).
\end{equation}
Equivalently, $\Res$ is homogeneous of degree $D/d_j$ in the $j$-th group of coefficients
$\{c_{j,I}:|I|=d_j\}$. Moreover, the total degree of $\Res$ in all the coefficients is
$\sum_{j=0}^{n}D/d_j$.
\end{lemma}

Since $\Res$ is a polynomial with integer coefficients, it extends by coefficient substitution to
homogeneous polynomials over an arbitrary commutative ring $A$. The following change-of-variables
formula holds in $A$.

\begin{lemma}
\label{lem:reschange}
\cite[\S5.13.1]{jouanolou} Let $A$ be a commutative ring, let $F_0,\dots,F_n\in A[x_0,\dots,x_n]$ be homogeneous
of degrees $d_0,\dots,d_n$ respectively, and let $\varphi=[U_{ij}]$. For
$F\in A[x_0,\dots,x_n]$, write
\[
F\circ\varphi:=F\Bigl(\sum_{j=0}^{n}U_{0j}x_j,\dots,\sum_{j=0}^{n}U_{nj}x_j\Bigr).
\]
Then
\begin{equation}
\label{eq:reschange}
\Res(F_0\circ\varphi,\dots,F_n\circ\varphi)=\det(\varphi)^{D}\Res(F_0,\dots,F_n),
\end{equation}
where the identity holds in $A$.
\end{lemma}

\begin{proposition}
\label{prop:betas}
Renumber the polynomials indexed by $T\subset\{1,\dots,q\}$ with $|T|=n+1$ as $F_0,\dots,F_n$, of
degrees $d_0,\dots,d_n$, and write $D=d_0\cdots d_n$. Let
\[
\prod_{i=0}^{n}\prod_{|I|=d_i}c_{i,I}^{\beta_{i,I}},\qquad \beta_{i,I}\in\ZZ_{\ge0},
\]
be a nonzero monomial in the expansion of $\Res(F_0,\dots,F_n)$. Then
\begin{equation}
\label{eq:beta1}
\sum_{I}\beta_{i,I}=\frac{D}{d_i}\qquad (i=0,\dots,n),
\end{equation}
and
\begin{equation}
\label{eq:beta2}
\sum_{i=0}^{n}\sum_{|I|=d_i}\beta_{i,I}I_k=D\qquad (0\le k\le n).
\end{equation}
\end{proposition}

\begin{proof}
Write $\Res(F_0,\dots,F_n)$ as a sum of monomials
\[
\Res(F_0,\dots,F_n)=\sum_{\beta}a_{\beta}\prod_{i=0}^{n}\prod_{|I|=d_i}c_{i,I}^{\beta_{i,I}},
\]
where $a_{\beta}\in\ZZ$ and $a_{\beta}\ne0$ for the given monomial. For brevity we write
$\sum_{i,I}:=\sum_{i=0}^{n}\sum_{|I|=d_i}$.

We first prove \eqref{eq:beta1},
\[
\Res(F_0,\dots\lambda F_i,\dots,F_n)
=\sum_{\beta}a_{\beta}\lambda^{\sum_{I}\beta_{i,I}}
\prod_{i=0}^{n}\prod_{|I|=d_i}c_{i,I}^{\beta_{i,I}} .
\]
By Lemma~\ref{lem:reshom} this is also equal to $\lambda^{D/d_i}\Res(F_0,\dots,F_n)$. Comparing the
coefficients of the same monomial $\prod c_{i,I}^{\beta_{i,I}}$ in the two expansions gives
\[
a_{\beta}\lambda^{\sum_{I}\beta_{i,I}}=a_{\beta}\lambda^{D/d_i}.
\]
Since $a_{\beta}\ne0$, comparing the exponents of $\lambda$ yields
\[
\sum_{I}\beta_{i,I}=\frac{D}{d_i}.
\]

We next prove \eqref{eq:beta2}. Take $\varphi=\diag(s_0,\dots,s_n)$. Then
$c_{i,I}\mapsto c_{i,I}\prod_{k=0}^{n}s_k^{I_k}$, so that
\[
\begin{aligned}
\Res(F_0\circ\varphi,\dots,F_n\circ\varphi)
&=\sum_{\beta}a_{\beta}\prod_{i=0}^{n}\prod_{|I|=d_i}
\Bigl(c_{i,I}\prod_{k=0}^{n}s_k^{I_k}\Bigr)^{\beta_{i,I}}\\
&=\sum_{\beta}a_{\beta}\Bigl(\prod_{i,I}c_{i,I}^{\beta_{i,I}}\Bigr)
\prod_{k=0}^{n}s_k^{\sum_{i,I}\beta_{i,I}I_k} .
\end{aligned}
\]
By Lemma~\ref{lem:reschange} this is also equal to
$\bigl(\prod_{k=0}^{n}s_k\bigr)^{D}\Res(F_0,\dots,F_n)$. Comparing the coefficients of the same
monomial $\prod c_{i,I}^{\beta_{i,I}}$ gives
\[
\prod_{k=0}^{n}s_k^{\sum_{i,I}\beta_{i,I}I_k}=\Bigl(\prod_{k=0}^{n}s_k\Bigr)^{D}.
\]
Since $a_{\beta}\ne0$, comparing the exponents of $s_k$ yields
\[
\sum_{i,I}\beta_{i,I}I_k=D.
\]
\end{proof}

\section{Proof of Theorem~\ref{thm:main}}

In this section we first associate the tropical hypersurfaces in general position with complex
homogeneous polynomials, and we then use the multivariate resultant to establish an inequality for the
support functions. Finally, we apply the tropical Jensen formula to prove
Theorem~\ref{thm:main}.

\subsection{Tropical hypersurfaces and complex polynomials}

Throughout this subsection we assume that $Q_1,\dots,Q_q$ are as in \eqref{eq:tropoly}, with degrees
$d_j$ and coefficients $a_{jI}$. In addition, the hypersurfaces $V(Q_1),V(Q_2),\dots,V(Q_q)$ are in
general position in $\TP^n$, that is, \eqref{eq:gp} holds.

For each real number $t>1$, define an ordinary complex homogeneous polynomial
\begin{equation}
\label{eq:Pjt}
P_{j,t}(X):=\sum_{I\in S_j}t^{a_{jI}}X^{I}.
\end{equation}
Formula \eqref{eq:Pjt} uses ordinary addition and ordinary multiplication.

\begin{lemma}
\label{lem:t0}
There exists $t_0>1$ such that for every $t\ge t_0$ and every subset $T\subset\{1,\dots,q\}$ with
$|T|=n+1$, the complex homogeneous polynomials $P_{j,t}$ $(j\in T)$ have no common zero in
$\PP^n(\CC)$.
\end{lemma}

\begin{proof}
Suppose that the assertion fails. Then one can choose $t_\nu\to\infty$ such that for each $t_\nu$ some
collection of $n+1$ of the polynomials has a common zero. There are only finitely many index
combinations, so after passing to a subsequence we may fix the same index set $T$ with $|T|=n+1$. For
each $\nu$, denote this common zero by $[z_\nu]\in\PP^n(\CC)$, that is, $P_{j,t_\nu}(z_\nu)=0$ for all
$j\in T$, where $z_\nu=(z_{\nu,0},\dots,z_{\nu,n})$ are homogeneous coordinates of $[z_\nu]$. Since the
homogeneous coordinates of a projective point can be rescaled arbitrarily, we may choose the
representative so that
\[
\max_{0\le i\le n}|z_{\nu,i}|=1 .
\]
Then $0\le|z_{\nu,i}|\le1$, and at least one $|z_{\nu,i}|$ equals $1$. We adopt the convention
$\log_t0=-\infty$ and write
\[
w_{\nu,i}:=\log_{t_\nu}|z_{\nu,i}|\in[-\infty,0],\qquad w_\nu:=(w_{\nu,0},\dots,w_{\nu,n}).
\]
Since $\max_{i}|z_{\nu,i}|=1$, we have $\max_{i}w_{\nu,i}=0$, so these vectors lie in the compact set
\[
K=\Bigl\{w\in[-\infty,0]^{n+1}:\ \max_{i}w_i=0\Bigr\}.
\]
Passing to a subsequence once more, suppose $w_\nu\to w\in K$. Since at least one coordinate of $w$ is
$0$, the vector $w$ is not the vector all of whose entries are $-\infty$, so $w$ represents a point of
$\TP^n$.

Fix $j\in T$ and consider the absolute value of the $I$-th term. By the definition of the logarithm,
\begin{equation}
\label{eq:abs}
\bigl|t_\nu^{a_{jI}}z_\nu^{I}\bigr|=t_\nu^{a_{jI}}\prod_{i=0}^{n}|z_{\nu,i}|^{I_i}
=t_\nu^{a_{jI}+I\cdot w_\nu}.
\end{equation}
Assume that the maximum in $Q_j(w)$ is attained by a unique monomial, whose index we denote by
$I_*$. Since $Q_j$ is not a monomial, such a unique maximal value is necessarily finite. Then
there exists $\eta>0$ such that, for all sufficiently large $\nu$,
\[
\bigl(a_{jI_*}+I_*\cdot w_\nu\bigr)-\bigl(a_{jI}+I\cdot w_\nu\bigr)\ge\eta\qquad(I\ne I_*).
\]
Substituting this into \eqref{eq:abs} yields, for every nonmaximal term, the estimate
\[
\frac{\bigl|t_\nu^{a_{jI}}z_\nu^{I}\bigr|}
     {\bigl|t_\nu^{a_{jI_*}}z_\nu^{I_*}\bigr|}\le t_\nu^{-\eta}.
\]
Summing over all $I\ne I_*$ gives
\begin{equation}
\label{eq:sumabs}
\sum_{I\ne I_*}\bigl|t_\nu^{a_{jI}}z_\nu^{I}\bigr|
\le (|S_j|-1)\,t_\nu^{-\eta}\,\bigl|t_\nu^{a_{jI_*}}z_\nu^{I_*}\bigr| .
\end{equation}
Since $t_\nu\to\infty$, the factor $(|S_j|-1)t_\nu^{-\eta}$ is eventually smaller than $1$. The
triangle inequality then shows that the maximal term cannot be cancelled by the remaining terms, hence
$P_{j,t_\nu}(z_\nu)\ne0$, contradicting the choice of the common zero.

Since $j\in T$ was arbitrary, the maximum in $Q_j(w)$ is attained by at least two monomials for
every $j\in T$ (if $Q_j(w)=-\infty$, this holds because then all monomials of $Q_j$ vanish at
$w$). Hence $w\in\bigcap_{j\in T}V(Q_j)$ in the sense of \eqref{eq:trophypersurface}, which
contradicts the general position assumption \eqref{eq:gp}. Lemma~\ref{lem:t0} is proved.
\end{proof}

From now on we fix a sufficiently large $t$ and write $P_j:=P_{j,t}$. In the sequel we use only one
property: any $n+1$ of the polynomials $P_j$ have no common projective zero.

\subsection{An inequality for the support functions}

Take any subset $T\subset\{1,\dots,q\}$ with $|T|=n+1$. In the notation of
Proposition~\ref{prop:betas}, renumber the polynomials in $T$ as $F_0,\dots,F_n$, of degrees
$d_0,\dots,d_n$, and write $D=d_0\cdots d_n$. Consider the resultant $\Res$ of these $n+1$ complex
homogeneous polynomials, see Definition~\ref{def:resultant}. Take the coefficient vector $c=(c_{j,I})$
to be
\[
c_{j,I}=t^{a_{jI}}\ (I\in S_j),\qquad c_{j,I}=0\ (I\notin S_j).
\]
By Lemma~\ref{lem:t0}, these polynomials have no common zero in $\PP^n(\CC)$, hence $\Res(c)\ne0$.
Regard $\Res$ as a polynomial in the variables $\{c_{j,I}:j\in T,\ I\in S_j\}$ and set the remaining
variables to zero. Since its value at $c$ is nonzero, this polynomial is not identically zero, so it
has at least one monomial with nonzero coefficient
\[
\prod_{j\in T}\prod_{I\in S_j}c_{j,I}^{\beta_{j,I}},\qquad \beta_{j,I}\in\ZZ_{\ge0}.
\]
By Proposition~\ref{prop:betas}, these exponents satisfy
\begin{equation}
\label{eq:betaconstraints}
\sum_{I\in S_j}\beta_{j,I}=\frac{D}{d_j}\quad(j\in T),\qquad
\sum_{j\in T}\sum_{I\in S_j}\beta_{j,I}I_k=D\quad(0\le k\le n).
\end{equation}

\begin{lemma}
\label{lem:supportineq}
Let the hypersurfaces $V(Q_1),\dots,V(Q_q)$ be in general position in $\TP^n$. Then
\begin{equation}
\label{eq:supportineq}
\sum_{j=1}^{q}p_j(v)\ge (q-n-1)U(v)+\sum_{i=0}^{n}v_i
\end{equation}
for all $v\in\RR^{n+1}$.
\end{lemma}

\begin{proof}
We first show that
\begin{equation}
\label{eq:Tpart}
\sum_{j\in T}p_j(v)\ge\sum_{k=0}^{n}v_k
\end{equation}
for every $T$ with $|T|=n+1$.

Indeed, from $h_j(v)=\max_{I\in S_j}I\cdot v$ we have $I\cdot v\le h_j(v)$ for each $I$. Multiplying
by the nonnegative numbers $\beta_{j,I}$ and summing preserves the direction of the inequality, hence
\[
\begin{aligned}
\sum_{j\in T}\frac{D}{d_j}h_j(v)
&=\sum_{j\in T}\Bigl(\sum_{I\in S_j}\beta_{j,I}\Bigr)h_j(v)
=\sum_{j\in T,\,I\in S_j}\beta_{j,I}h_j(v)\\
&\ge\sum_{j\in T,\,I\in S_j}\beta_{j,I}(I\cdot v)
=\sum_{k=0}^{n}\Bigl(\sum_{j\in T,\,I\in S_j}\beta_{j,I}I_k\Bigr)v_k
=D\sum_{k=0}^{n}v_k .
\end{aligned}
\]
The first and the last expressions use the two formulas in \eqref{eq:betaconstraints}. Dividing by the
positive number $D$ and substituting $p_j=h_j/d_j$ gives \eqref{eq:Tpart}.

Now choose a permutation $\sigma$ depending on $v$ such that
$p_{(1)}(v)\le\dots\le p_{(q)}(v)$, where $p_{(\ell)}(v):=p_{\sigma(\ell)}(v)$; in case of equality
any ordering will do. Denote by $T_v$ the index set corresponding to the first $n+1$ terms. Choose $k$
with $v_k=U(v)$, and consider the ordinary coordinate point $E_k=[0:\dots:1:\dots:0]$. Since the
polynomials are homogeneous of positive degree, only the pure power $X_k^{d_j}$ among the terms of
$P_j(E_k)$ can be nonzero.

If none of the indices $j\in T_v$ carries this pure power, then $P_j(E_k)=0$ for all $j\in T_v$,
contradicting the fact that these $n+1$ polynomials have no common zero. Hence there exists
$j_*\in T_v$ with $P_{j_*}(E_k)\ne0$, that is, $X_k^{d_{j_*}}$ occurs in the expansion of $P_{j_*}$.
For this index,
\[
p_{j_*}(v)=\frac{h_{j_*}(v)}{d_{j_*}}\ge\frac{d_{j_*}v_k}{d_{j_*}}=U(v).
\]
Together with \eqref{eq:pU} this gives $p_{j_*}(v)=U(v)$. Since $j_*$ lies among the first $n+1$
terms,
\[
U(v)=p_{j_*}(v)\le p_{(n+1)}(v)\le U(v).
\]
Hence the $(n+1)$-st term equals $U(v)$. All the subsequent terms are not smaller than it and, by
\eqref{eq:pU}, not larger than $U(v)$, hence
\begin{equation}
\label{eq:pmax}
p_{(\ell)}(v)=U(v)\qquad(n+1\le\ell\le q).
\end{equation}
Finally, split the sum into the first $n+1$ terms and the remaining terms. For the first part use
\eqref{eq:Tpart} with the index set $T_v$, and for the second part use \eqref{eq:pmax}:
\begin{equation}
\label{eq:supportfinal}
\sum_{j=1}^{q}p_j(v)=\sum_{\ell=1}^{n+1}p_{(\ell)}(v)+\sum_{\ell=n+2}^{q}p_{(\ell)}(v)
\ge\sum_{i=0}^{n}v_i+(q-n-1)U(v).
\end{equation}
\end{proof}

\subsection{The proof of Theorem~\ref{thm:main}}

\begin{proof}
We continue to use the notation of Theorem~\ref{thm:main}.
\ For $v\in\TT^{n+1}$, put
$\lambda_{V(Q_j)}(v):=d_jU(v)+a_j^+-Q_j(v)$, as in \eqref{eq:weil}. By
\eqref{eq:sandwich} we have $Q_j(v)\ge h_j(v)+a_j^-$ and hence
$a_j^+-Q_j(v)\le a_j^+-a_j^--h_j(v)$. Dividing by $d_j>0$ and using $p_j=h_j/d_j$ we get
\begin{equation}
\label{eq:lambdad}
\frac{\lambda_{V(Q_j)}(v)}{d_j}
=U(v)+\frac{a_j^+-Q_j(v)}{d_j}
\le U(v)-p_j(v)+\frac{a_j^+-a_j^-}{d_j}.
\end{equation}
Summing \eqref{eq:lambdad} over $j=1,\dots,q$ gives
\[
\sum_{j=1}^{q}\frac{\lambda_{V(Q_j)}(v)}{d_j}
\le qU(v)-\sum_{j=1}^{q}p_j(v)+\sum_{j=1}^{q}\frac{a_j^+-a_j^-}{d_j}.
\]
By Lemma~\ref{lem:supportineq},
$\sum_{j=1}^{q}p_j(v)\ge(q-n-1)U(v)+\sum_{i=0}^{n}v_i$. Substituting this bound and collecting the
terms in $U(v)$, we obtain
\begin{equation}
\label{eq:lambdasum}
\sum_{j=1}^{q}\frac{\lambda_{V(Q_j)}(v)}{d_j}
\le (n+1)U(v)-\sum_{i=0}^{n}v_i+\sum_{j=1}^{q}\frac{a_j^+-a_j^-}{d_j}.
\end{equation}

Since \eqref{eq:lambdasum} holds for every $v\in\TT^{n+1}$, we may
substitute $v=\mathbf{f}(r\theta)$, where $r\ge0$ and $\theta\in S^{k-1}$ are arbitrary, and then
integrate the resulting inequality over $S^{k-1}$ with respect to the normalized measure
$d\sigma/\omega_k$. On the left-hand side, the definition \eqref{eq:mf} of the proximity function gives
\begin{equation}
\label{eq:intmf}
\frac{1}{\omega_k}\int_{S^{k-1}}\sum_{j=1}^{q}\frac{\lambda_{V(Q_j)}(f(r\theta))}{d_j}\,d\sigma(\theta)
=\sum_{j=1}^{q}\frac{m_f(r,V(Q_j))}{d_j}.
\end{equation}
On the right-hand side we use that $U(\mathbf{f}(x))=\max_{0\le i\le n}f_i(x)=\|\mathbf{f}(x)\|$ and
the two identities
\begin{align}
\frac{1}{\omega_k}\int_{S^{k-1}}\|\mathbf{f}(r\theta)\|\,d\sigma(\theta)
&=T_f(r)+\|\mathbf{f}(0)\|,\notag\\
\frac{1}{\omega_k}\int_{S^{k-1}}\sum_{i=0}^{n}f_i(r\theta)\,d\sigma(\theta)
&=\sum_{i=0}^{n}N(r,1_\TT\tl f_i)+\sum_{i=0}^{n}f_i(0).\label{eq:averages}
\end{align}
The first identity is the definition \eqref{eq:Tf} of $T_f$. For the second, we apply the tropical
Jensen formula \eqref{eq:Nk} to each $u=f_i$ and obtain
\[
\frac{1}{\omega_k}\int_{S^{k-1}}f_i(r\theta)\,d\sigma(\theta)=N(r,1_\TT\tl f_i)+f_i(0)
\qquad(i=0,\dots,n);
\]
summing these identities over $i$ gives the second formula in
\eqref{eq:averages}. Combining \eqref{eq:lambdasum}, \eqref{eq:intmf} and \eqref{eq:averages}, we
obtain
\begin{equation}
\label{eq:mfs}
\sum_{j=1}^{q}\frac{m_f(r,V(Q_j))}{d_j}
\le (n+1)T_f(r)-\sum_{i=0}^{n}N(r,1_\TT\tl f_i)+C_0,
\end{equation}
where
\[
C_0:=(n+1)\|\mathbf{f}(0)\|-\sum_{i=0}^{n}f_i(0)+\sum_{j=1}^{q}\frac{a_j^+-a_j^-}{d_j}
\]
does not depend on $r$.

By the first main theorem \eqref{eq:fmt}, we have
$m_f(r,V(Q_j))/d_j=T_f(r)-N_f(r,V(Q_j))/d_j+O(1)$ for every $j$. Substituting this into
\eqref{eq:mfs}, rearranging, and absorbing the constant $C_0$ into $O(1)$, we obtain
\begin{equation}
\label{eq:main}
(q-n-1)T_f(r)\le\sum_{j=1}^{q}\frac{N_f(r,V(Q_j))}{d_j}-\sum_{i=0}^{n}N(r,1_\TT\tl f_i)+O(1),
\end{equation}
which is the inequality of Theorem~\ref{thm:main}. \qedhere
\end{proof}
\section{Sharpness of the constant, and the failure of the $d$-refinement}
\label{sec:drefinement}

This section is devoted to the constant in Corollary~\ref{cor:defect}. We begin by computing the
defect of a tropical curve of linear growth exactly.

Assume that $k=1$ and $f\colon\RR\to\TP^n$ is a tropical holomorphic curve with reduced
representation $\mathbf{f}=(f_0,\dots,f_n)$ as in \eqref{eq:Tf}. For a vector
$u=(u_0,\dots,u_n)\in\RR^{n+1}$ we write
\[
\spread(u):=\max_{0\le i\le n}u_i-\min_{0\le i\le n}u_i ,
\]
and for a homogeneous tropical polynomial $Q=\bigoplus_{I\in S}a_I\otimes v^{I}$ of degree $d$ we
write
\[
\operatorname{span}_u(Q):=\max_{I\in S}I\cdot u-\min_{I\in S}I\cdot u .
\]

\begin{lemma}
\label{lem:defectformula}
Let $f\colon\RR\to\TP^n$ be the tropical holomorphic curve with reduced representation
$\mathbf{f}(x)=(u_0x+b_0,\dots,u_nx+b_n)$, where $u,b\in\RR^{n+1}$ and $\spread(u)>0$. Let $Q$ be a
homogeneous tropical polynomial of degree $d$ defining a tropical hypersurface $V(Q)$ in the sense of
Definition~\ref{def:trophypersurface}. Then, as $r\to\infty$,
\begin{equation}
\label{eq:Tcurve}
T_f(r)=\tfrac12\spread(u)\,r+O(1),\qquad
N_f(r,V(Q))=\tfrac12\operatorname{span}_u(Q)\,r+O(1),
\end{equation}
and consequently
\begin{equation}
\label{eq:deltaformula}
\delta_f(V(Q))=1-\frac{\operatorname{span}_u(Q)}{d\,\spread(u)}.
\end{equation}
\end{lemma}

\begin{proof}
Since $k=1$, the normalized integral over $S^{0}(1)=\{-1,1\}$ is the arithmetic mean, so by
\eqref{eq:Tf} and \eqref{eq:Nk},
\[
T_f(r)=\tfrac12\bigl(\|\mathbf{f}(r)\|+\|\mathbf{f}(-r)\|\bigr)-\|\mathbf{f}(0)\| .
\]
Choose indices $i_+$ and $i_-$ with $u_{i_+}=\max_i u_i$ and $u_{i_-}=\min_i u_i$. For all
sufficiently large $r$ we have $\|\mathbf{f}(r)\|=\max_i(u_ir+b_i)=u_{i_+}r+b_{i_+}$ and
$\|\mathbf{f}(-r)\|=-u_{i_-}r+b_{i_-}$, which gives the first identity in \eqref{eq:Tcurve}.

For the second, note that
$Q(f)(x)=\max_{I\in S}\bigl(a_I+I\cdot b+(I\cdot u)x\bigr)$ is a tropical entire function of $x$, so
the exact form \eqref{eq:Nk} of the tropical Jensen formula applies and yields
\[
N_f(r,V(Q))=N(r,1_\TT\tl Q(f))=\tfrac12\bigl(Q(f)(r)+Q(f)(-r)\bigr)-Q(f)(0) .
\]
For all sufficiently large $r$, $Q(f)(r)=\bigl(\max_{I\in S}I\cdot u\bigr)r+O(1)$ and
$Q(f)(-r)=-\bigl(\min_{I\in S}I\cdot u\bigr)r+O(1)$; this is the second identity in
\eqref{eq:Tcurve}. Then by the definition of the defect, it gives \eqref{eq:deltaformula}.
\end{proof}

\begin{lemma}[Arbitrary dimension]
\label{lem:defectgeneralk}
Let $f\colon\RR^k\to\TP^n$ be the nonconstant tropical holomorphic map with reduced representation
$\mathbf f(x)=(b_0+\langle u_0,x\rangle,\dots,b_n+\langle u_n,x\rangle)$, where $b_i\in\RR$ and
$u_i\in\RR^k$. Let $Q$ be a homogeneous tropical polynomial of degree $d$ with support $S$ defining a
tropical hypersurface $V(Q)$, and for $I\in\ZZ_{\ge0}^{n+1}$ put $U_I:=\sum_{i=0}^{n}I_iu_i\in\RR^k$.
Then
\begin{equation}
\label{eq:defectgeneralk}
\delta_f(V(Q))=1-\frac1d\cdot
\frac{\displaystyle\int_{S^{k-1}}\max_{I\in S}\langle U_I,\theta\rangle\,d\sigma}
{\displaystyle\int_{S^{k-1}}\max_{0\le i\le n}\langle u_i,\theta\rangle\,d\sigma}\ \ge 0,
\end{equation}
where $d\sigma$ denotes the measure on $S^{k-1}(1)$ normalized by $\omega_k$.
\end{lemma}

\begin{proof}
As $r\to\infty$ we have, uniformly in $\theta\in S^{k-1}$,
\[
\|\mathbf f(r\theta)\|=\max_i\bigl(b_i+r\langle u_i,\theta\rangle\bigr)
=r\max_i\langle u_i,\theta\rangle+O(1),
\]
and likewise $Q(f)(r\theta)=\max_{I\in S}\bigl(a_I+I\cdot b+r\langle U_I,\theta\rangle\bigr)
=r\max_{I\in S}\langle U_I,\theta\rangle+O(1)$. Integrating these expansions against the normalized
measure, and using \eqref{eq:Tf} and the exact form \eqref{eq:Nk} of the tropical Jensen formula,
gives $T_f(r)=rA_1+O(1)$ and $N_f(r,V(Q))=rA_S+O(1)$, where $A_1$ and $A_S$ stand for the two
integrals appearing in \eqref{eq:defectgeneralk}; note that $A_1>0$ since $f$ is nonconstant. The
first main theorem \eqref{eq:fmt} then gives the identity. Finally $A_S\le d\,A_1$, because
$\langle U_I,\theta\rangle=\sum_iI_i\langle u_i,\theta\rangle\le d\max_i\langle u_i,\theta\rangle$
whenever $|I|=d$, and integration preserves the inequality.
\end{proof}

Corollary~\ref{cor:defect} asserts that $\sum_j\delta_f(V(Q_j))\le n+1$ for hypersurfaces in general
position. The following example shows that the constant $n+1$ is attained.

\begin{example}
\label{prop:sharp}
Let $n=3$, $d=2$, $k=1$, and let $f\colon\RR\to\TP^3$ be the tropical holomorphic curve with reduced
representation $\mathbf f(x)=(0,x,2x,3x)$, that is $u=(0,1,2,3)$ and $b=(0,0,0,0)$. For $i=1,2,3$ put
\[
Q_i=a_i\,v_3^{\otimes2}\oplus b_i\,v_2^{\otimes2},
\qquad
Q_{i+3}=c_i\,v_1^{\otimes2}\oplus d_i\,v_0^{\otimes2},
\]
where all coefficients are finite and nonzero, the three ratios $b_i/a_i$ are pairwise distinct, and
the three ratios $d_i/c_i$ are pairwise distinct. Then $V(Q_1),\dots,V(Q_6)$ are tropical hypersurfaces
in general position, and
\[
\sum_{j=1}^{6}\delta_f(V(Q_j))=4=n+1 .
\]
\end{example}

\begin{proof}
Since $Q_i$ has exactly two monomials, its corner locus is the hyperplane
\[
V(Q_i)=\{2v_3+a_i=2v_2+b_i\}=\bigl\{v_3-v_2=\tfrac12(b_i-a_i)\bigr\},
\]
and likewise $V(Q_{i+3})=\bigl\{v_1-v_0=\tfrac12(d_i-c_i)\bigr\}$.
Within each family the constants are pairwise distinct, so the three hypersurfaces of a family are
parallel and pairwise disjoint.

Let $T\subset\{1,\dots,6\}$ with $|T|=4$. By the pigeonhole principle $T$ contains two indices from
the same family, and the corresponding hypersurfaces are disjoint; hence
$\bigcap_{j\in T}V(Q_j)=\varnothing$. Therefore the six hypersurfaces are in general position.

It remains to compute the defects, and by Lemma~\ref{lem:defectformula} this amounts to computing the
spans. For $Q_i$ the support is $\{2e_3,2e_2\}$, so $I\cdot u$ takes the values $2u_3=6$ and $2u_2=4$;
hence $\operatorname{span}_u(Q_i)=2$ and, since $d\,\spread(u)=2\cdot 3=6$,
\[
\delta_f(V(Q_i))=1-\frac{2}{6}=\frac23 .
\]
The same computation with $u_1=1$ and $u_0=0$ gives $\delta_f(V(Q_{i+3}))=2/3$. Consequently
$\sum_{j=1}^{6}\delta_f(V(Q_j))=6\cdot\frac23=4$.

Note that the coordinates of $f$ are linear, so $N(r,1_\TT\tl f_i)\equiv0$ for $i=0,1,2,3$ and hence
$c_f=0$; the example therefore attains the sharpened inequality \eqref{eq:sharpened} as well. This is
no accident: by Corollary~\ref{cor:sharpened} the equality $\sum_j\delta_f=n+1$ forces $c_f=0$.
\end{proof}

In complex vaue distribution theory, Griffiths asked whether the defect relationship $\sum_j\delta_f\le(n+1)/d$ can hold (see \cite{griffiths, shiffman, carlsongriffiths}). The next example below shows that the constant $\frac{n+1}{d}$ cannot be attained. 

\begin{example}[No hypotheses at all]
\label{ex:nohyp}
Let $n=1$, $d=3$, $q=2$ and $\mathbf f(x)=(1:x)$, that is $u=(0,1)$ and $b=(0,0)$, so that
$\spread(u)=1$. Let
\[
Q_1=v_1^{\otimes 3}\oplus v_0\otimes v_1^{\otimes 2},
\qquad
Q_2=v_0^{\otimes 3}\oplus c\otimes v_0^{\otimes 2}\otimes v_1 ,
\]
with $c\ne0$. Both $Q_1$ and $Q_2$ are non-monomials, so they define tropical hypersurfaces. Their
corner loci are
\[
V(Q_1)=\{v_0=v_1\}\cup\{[1{:}{-}\infty]\},
\qquad
V(Q_2)=\{v_0-v_1=c\}\cup\{[{-}\infty{:}1]\},
\]
so that $V(Q_1)\cap V(Q_2)=\varnothing$: the two hypersurfaces are in general position. Since
$S_1=\{(0,3),(1,2)\}$ and $S_2=\{(3,0),(2,1)\}$, the values of $I\cdot u$ are $3,2$ and $0,1$
respectively, so $\operatorname{span}_u(Q_1)=\operatorname{span}_u(Q_2)=1$, since $d\,\spread(u)=3\cdot 1=3$ and
Lemma~\ref{lem:defectformula} gives
\[
\delta_f(V(Q_1))=\delta_f(V(Q_2))=1-\tfrac13=\tfrac23,
\qquad
\sum_{j=1}^{2}\delta_f(V(Q_j))=\tfrac43>\tfrac23=\frac{n+1}{d} .
\]
\end{example}

\end{document}